\documentclass[oneside,a4paper,11pt,reqno]{amsart}

\usepackage{amsmath,amssymb,amsfonts,amsthm,mathtools}
\usepackage{palatino,mathrsfs,enumitem,url,graphicx}
\usepackage[T1]{fontenc}
\usepackage{xcolor}

\usepackage[nocompress]{cite}

\usepackage{needspace}

\definecolor{citegreen}{rgb}{0,0.5,0}
\definecolor{refred}{rgb}{0.7,0,0}
\usepackage[colorlinks,linkcolor=refred,citecolor=citegreen,urlcolor=blue]{hyperref}

\mathtoolsset{showonlyrefs}

\usepackage{a4wide}

\newcommand{\R}{\mathbb{R}}
\newcommand{\PP}{\mathbb{P}}
\newcommand{\SSS}{\mathbb{S}}
\newcommand{\MM}{\mathbb{M}}
\newcommand{\Haus}{\mathcal{H}}
\newcommand{\injrad}{\mathrm{inj}}
\newcommand{\cut}{\mathrm{Cut}}
\newcommand{\Ric}{\mathrm{Ric}}
\newcommand{\Sec}{\mathrm{Sec}}
\newcommand{\Hess}{\mathrm{Hess}}
\newcommand{\sn}{\mathrm{sn}}
\newcommand{\AVR}{\mathrm{AVR}}
\newcommand{\cJ}{\Theta}
\DeclareRobustCommand{\rchi}{{\mathpalette\irchi\relax}}
\newcommand{\irchi}[2]{\raisebox{1.5pt}{$#1\chi$}}
\newcommand{\wsphere}{\rchi}
\newcommand{\Id}{\mathrm{Id}}
\newcommand{\varempty}{\text{\rm{\O}}}
\DeclareMathOperator{\vol}{Vol}
\DeclareMathOperator{\tr}{tr}
\DeclareMathOperator{\Per}{Per}

\DeclarePairedDelimiter{\abs}{\lvert}{\rvert}
\newtheorem{theorem}{Theorem}[section]
\newtheorem{proposition}[theorem]{Proposition}
\newtheorem{lemma}[theorem]{Lemma}
\newtheorem{corollary}[theorem]{Corollary}
\theoremstyle{remark}
\newtheorem{remark}[theorem]{Remark}
\newtheorem{example}[theorem]{Example}
\newtheorem*{ackn}{Acknowledgments}
\newtheorem*{AI}{AI usage statement and timeline}

\numberwithin{equation}{section}

\title[On the volume of balls and spheres in Riemannian manifolds]{On the volume of balls and spheres\\ in Riemannian manifolds}
\author{Mattia Fogagnolo}
\address{Dipartimento di Matematica ``Tullio Levi--Civita''\\Universit\`a degli Studi di Padova, Italy}
\email{mattia.fogagnolo@unipd.it}
\author{Carlo Mantegazza}
\address{Dipartimento di Matematica e Applicazioni ``R. Caccioppoli''\\Universit\`a degli Studi di Napoli Federico II, Italy}
\email{carlo.mantegazza@unina.it}
\date{\today}

\begin{document}
\begin{abstract}
We study the volume of the metric balls and the Hausdorff area of the metric spheres of a complete Riemannian manifold, at every radius, hence also when the sphere meets the cut locus of the center. The known area formulas distinguish three quantities: the left limit of the area, the Hausdorff area and the perimeter of the ball, which equals the right limit. We recall these formulas and the monotonicity, under a lower bound on the Ricci tensor, of these areas normalized by those of the corresponding simply connected space form. We prove a two--radius rigidity theorem for normalized areas, without imposing any relation between the radii and the injectivity radius, whose conclusion is that the outer radius does not exceed the injectivity radius and the corresponding open ball is isometric to a ball in the simply connected space form. The sharp statement involves the perimeter at the inner radius and the left limit of the area at the outer one. We also obtain strict comparison inequalities for the normalized areas and prove that, in the noncompact case, their limits at infinity are never attained, unless the manifold is isometric to the corresponding simply connected space form.
\end{abstract}

\maketitle
\section{Introduction}\label{sec:introduction}
Let $(M,g)$ be a complete, connected Riemannian manifold of dimension $n\geqslant2$, with distance $d$, and let $p$ be a point of $M$. We denote by $B_r(p)$ the open metric ball of radius $r$ about $p$, and by $\partial B_r(p)=\{q\in M\,\,\vert\,\,d(p,q)=r\}$ the corresponding metric sphere. The functions
\begin{equation}\label{eq:basic}
V_p(r)=\vol(B_r(p))\qquad\text{and}\qquad A_p(r)=\Haus^{n-1}(\partial B_r(p))
\end{equation}
measure their Riemannian volume and their Hausdorff area, where $\Haus^{n-1}$ is the $(n-1)$--dimensional Hausdorff measure of the metric space $(M,d)$. We shall compare them with the corresponding functions $V_K$ and $A_K$ in the simply connected $n$--dimensional space form $\MM_K^n$ of sectional curvature $K\in\R$.

The volume comparison theorem of Bishop--Gromov~\cite{bishop1,bishop2,gromov1} and its rigidity statements are classical; see, for instance,~\cite{chavel,petersen3,sakai}. For the area of a metric sphere, however, it is important to distinguish what happens before and after its intersection with the cut locus $\cut_p$ of the point $p$. Indeed, while $V_p$ is continuous, $A_p$ need not be, and the area computed in geodesic polar coordinates, where every point of the sphere is counted as many times as the number of minimizing geodesics connecting it to $p$, need not agree with either the Hausdorff area of the sphere or the perimeter of the corresponding ball. Grimaldi--Pansu~\cite[Theorem~1]{gripansu} proved the pointwise monotonicity, under a lower bound on the Ricci tensor, of the ratio between the Hausdorff area of the metric spheres and the area of the spheres of the same radius in the hyperbolic space with the corresponding curvature, together with the existence of the one--sided limits of the derivative of the volume of the balls and the formula for its jumps. Their argument already uses, as a weight at the cut points, the reciprocal of the number of minimizing geodesics~\cite[p.~302]{gripansu}. The area formulas that we use, including the precise value at a jump, are also stated explicitly in Bianchini--Mari--Rigoli~\cite[Section~1.1 and Proposition~1.2]{BMR09}; see also~\cite{BMRigoli}. The monotonicity is also stated, as a form of the Bishop--Gromov inequality, in~\cite[Section~2.1]{GP11}.

A different line of work concerns the finer regularity of the function $V_p$: for surfaces, Pansu~\cite[Theorems~1--2]{pansu97} describes Puiseux--type singularities for generic smooth metrics and proves that the volume of the balls and its derivative are semianalytic for complete real--analytic metrics. See also Grimaldi--Pansu~\cite{GP97dim2,GP01} and Ardizzone--Grimaldi--Pansu~\cite{AGP02} for related results on the number and structure of singularities. These investigations do not address the two--radius comparison rigidity considered below. The area formulas and their monotonicity are thus not new, but the three notions of area are not always distinguished, which may lead to ambiguities in the equality statements (see Remark~\ref{rem:one-radius}).

The purpose of this note is to collect the precise pointwise relationships in a single formulation, explain the geometric mechanisms behind them, and discuss their consequences for comparison and rigidity. At a radius $r$ for which the intersection of $\partial B_r(p)$ with the cut locus has positive area, which we call a \emph{jump radius}, one has
\begin{equation}\label{eq:intro-triple}
A_p(r^+)=\Per(B_r(p))\ <\ A_p(r)
=\frac{A_p(r^-)+A_p(r^+)}2\ <\ A_p(r^-)\,.
\end{equation}
Here $A_p(r^-)$ and $A_p(r^+)$ are the one--sided limits of the function $A_p$ at $r$, while $\Per$ denotes the perimeter in the sense of De~Giorgi (see~\cite{ambfupa}). Formula~\eqref{eq:intro-triple} has an elementary geometric interpretation: in the left limit every point of the sphere is counted as many times as the number of minimizing geodesics connecting it to $p$, in the Hausdorff area every point is counted once, and the right limit is the area of the part of the sphere outside the cut locus. Jump radii are related to the ``exceptional'' values of the distance function from a curve in a surface, a notion which goes back to Hartman~\cite{hartman64} (see also~\cite{shiotan93} and the book~\cite[p.~152]{shioshiotan03}) and which is wider: it only requires that there is, at that distance, at least one cut point which is focal along some minimizing geodesic, or is reached by more than two minimizing geodesics, or by exactly two with opposite velocities there. We state the complete result in Theorem~\ref{thm:structure}, and retain a proof of those identities that will be used in the rigidity argument. The round real projective space provides a particularly transparent example.

We suppose now that the Ricci tensor of $(M,g)$ satisfies $\Ric\geqslant(n-1)Kg$, for some $K\in\R$. The three \emph{normalized areas}
\[
\frac{A_p(r^-)}{A_K(r)}\,,\qquad\frac{A_p(r)}{A_K(r)}\,,\qquad\frac{\Per(B_r(p))}{A_K(r)}
\]
are then nonincreasing functions of the radius $r$ in the interval $(0,\pi/\sqrt{K})$, with the convention that $\pi/\sqrt{K}=+\infty$ when $K\leqslant0$ (see Theorem~\ref{thm:bg}). The principal question of this note is what the equality of these quantities at two radii says about the geometry, when neither radius is assumed to be smaller than the injectivity radius $\injrad(p)$ of $M$ at the point $p$. Our main result is the following.

\Needspace{8\baselineskip}
\begin{theorem}[Two--radius area rigidity]\label{thm:rigidity}
Let $(M,g)$ be a complete, connected Riemannian manifold of dimension $n\geqslant2$ with $\Ric\geqslant(n-1)Kg$, for some $K\in\R$, and let $p\in M$. If $0<s<r<\pi/\sqrt{K}$ are such that $\partial B_r(p)\ne\varempty$ and
\begin{equation}\label{eq:sharp-hyp}
\frac{\Per(B_s(p))}{A_K(s)}=\frac{A_p(r^-)}{A_K(r)}\,,
\end{equation}
then $r\leqslant\injrad(p)$, the ball $B_r(p)$ is isometric to the open ball of radius $r$ in $\MM_K^n$ and $A_p(t)=A_K(t)$, for every $0<t<r$. Moreover, at the outer radius the following two identities hold:
\begin{equation}\label{eq:outer-values}
\begin{gathered}
A_p(r)=A_K(r)-\Haus^{n-1}(\partial B_r(p)\cap\cut_p)\\[3pt]
\text{and}\\[3pt]
\Per(B_r(p))=A_K(r)-2\Haus^{n-1}(\partial B_r(p)\cap\cut_p)\,.
\end{gathered}
\end{equation}
\end{theorem}

The equality~\eqref{eq:sharp-hyp} governs all the possible equalities between the normalized areas at two different radii. Indeed, by their monotonicity and formula~\eqref{eq:intro-triple} (at a radius which is not a jump radius the three areas coincide), for every $0<s<r<\pi/\sqrt{K}$ we have
\[
\frac{\Per(B_r(p))}{A_K(r)}\leqslant\frac{A_p(r)}{A_K(r)}\leqslant\frac{A_p(r^-)}{A_K(r)}
\leqslant\frac{\Per(B_s(p))}{A_K(s)}\leqslant\frac{A_p(s)}{A_K(s)}\leqslant\frac{A_p(s^-)}{A_K(s)}\,,
\]
where the equality~\eqref{eq:sharp-hyp} is the one between the two middle terms. Hence, if any of the three normalized areas at $s$ coincides with any of the three at $r$, all the terms between them are equal: in particular, the equality~\eqref{eq:sharp-hyp} holds and Theorem~\ref{thm:rigidity} applies, provided that $\partial B_r(p)\ne\varempty$. This is the case, for instance, if
\begin{equation}\label{eq:intro-equality}
\frac{A_p(s)}{A_K(s)}=\frac{A_p(r)}{A_K(r)}\,,
\end{equation}
and in this case we also have $A_p(r)=A_p(r^-)$, so that the intersection of $\partial B_r(p)$ with the cut locus has zero area and $A_p(r)=A_K(r)$. In general, this intersection can have positive area, as in the real projective space, where the equality~\eqref{eq:sharp-hyp} holds with $K=1$ and $r=\pi/2$, for every $s<\pi/2$ (see Remark~\ref{rem:sharp}).

We underline that no relation between the two radii and the injectivity radius is assumed: it is a consequence of the equality that there are no cut points of $p$ in the ball $B_r(p)$. Along each minimizing geodesic the argument is the classical one, based on the Riccati comparison; the additional step is an observation concerning the cut time of the geodesics from $p$, as a function on the unit sphere of the tangent space at $p$, which is connected (see Section~\ref{sec:rigidity}).

If the equality $A_p(r)=A_K(r)$ holds at a single radius, then $V_p(r)=V_K(r)$ and the conclusion follows by the classical equality case in Bishop's inequality (see Remark~\ref{rem:one-radius}), while the analogous two--radius rigidity for the volumes of the balls is also well known (see, for instance,~\cite[Theorem~4.3]{Esch2}). For the areas of two spheres, the equality~\eqref{eq:intro-equality} implies that the volume of the annulus between them is the largest possible, relative to the area of the inner sphere, which is the assumption of the ``volume annulus implies metric annulus'' theorem of Cheeger and Colding~\cite[Section~4]{cheegcold} (see also~\cite[Section~5]{weisurvey}), whose conclusion is that the annulus is isometric to a warped product over some cross section, with the same warping function as in $\MM_K^n$ (a cone, when $K=0$). Theorem~\ref{thm:rigidity} shows that, when the center is a point of the manifold and the bound on the Ricci tensor holds in the whole ball, the cross section is necessarily a round sphere and the whole ball $B_r(p)$ is isometric to a ball in the corresponding simply connected space form, without assuming that $r<\injrad(p)$ (see Remark~\ref{rem:cc}).

Finally, we mention that the recent preprint of Kwong~\cite[Remark~3 and Theorems~8--9]{Kwong26} studies averages over the centers of metric balls on closed manifolds and obtains comparison estimates involving the scalar curvature, by means of an area identity which holds at almost every radius; we discuss the values at the jump radii in Remark~\ref{rem:average-kwong}. 

\begin{ackn}
The authors thank Luca Benatti, Stefano Borghini
and Camillo Brena for having pointed out a literature gap about the results contained in this note.
The authors thank Luciano Mari for several interesting conversations on the topic.
The authors are members of INdAM--GNAMPA. The second author is supported by the STARS project “DEFORM” of the University of
Padova.
\end{ackn}

\begin{AI}
The problem and the main arguments were discussed and substantially worked out by the authors back in 2023--2024. In the last few months, the authors completed the work with the aid of publicly available LLMs.
In particular, the authors used ChatGPT Astra (OpenAI) and Claude Opus and Fable (Anthropic) for language editing, LaTeX and bibliographic checks, and for assistance in drafting, organizing and checking the mathematical arguments. All the statements and the proofs were verified by the authors, who take full responsibility for the content of the manuscript.
\end{AI}

\section{Areas of metric spheres and volumes of balls}\label{sec:area}
We first fix the geometric notation that is needed to deal with the cut locus. Let $\SSS_p^{n-1}$ be the unit sphere in the tangent space $T_pM$, with its standard measure $\mu$ and total area $\omega_{n-1}$, and let $\exp_p$ be the exponential map of $(M,g)$ at the point $p$. For a unit vector $v\in\SSS_p^{n-1}$, which we also call a \emph{direction}, we write $\gamma_v(t)=\exp_p(tv)$ and we denote by
\begin{equation}\label{eq:cuttime}
\rho_p(v)=\sup\bigl\{t>0\,\,\big\vert\,\,d(p,\gamma_v(t))=t\bigr\}\in(0,+\infty]
\end{equation}
its cut time. The function $\rho_p:\SSS_p^{n-1}\to(0,+\infty]$ is continuous and $\injrad(p)=\inf_{v\in\SSS_p^{n-1}}\rho_p(v)$. If $\cut_p$ denotes the cut locus of $p$, then
\begin{equation}\label{eq:sphere-and-cut}
\begin{gathered}
\partial B_r(p)=\bigl\{\exp_p(rv)\,\,\big\vert\,\,\rho_p(v)\geqslant r\bigr\}\\[3pt]
\text{and}\\[3pt]
F_r=\partial B_r(p)\cap\cut_p=\bigl\{\exp_p(rv)\,\,\big\vert\,\,\rho_p(v)=r\bigr\}\,.
\end{gathered}
\end{equation}
The exponential map is a diffeomorphism from the star--shaped set
$\{tv\,\,\vert\,\,v\in\SSS_p^{n-1},\ 0\leqslant t<\rho_p(v)\}$ onto
$M\setminus\cut_p$; in particular, the distance function $d_p=d(p,\cdot)$
is smooth away from $p$ and its cut locus and satisfies $\abs{\nabla d_p}=1$
there. The cut locus is closed and has zero Riemannian volume.
These facts, together with the continuity of $\rho_p$, are classical;
we refer to~\cite{chavel,itohtana,petersen3,sakai} for their proofs.

The finer structure of the cut locus is relevant because in the Hausdorff area of a sphere every point is counted once, whereas, when the sphere is parametrized by means of the exponential map, a point is counted as many times as the number of minimizing geodesics connecting it to $p$.
We recall the following result.

\begin{theorem}
\label{thm:cutstructure}
The set of points of $\cut_p$ which are conjugate to $p$ along some
minimizing geodesic has zero $\Haus^{n-1}$--measure. More precisely,
its Hausdorff dimension is at most $n-2$. Outside a subset of Hausdorff dimension at most $n-2$, the set $\cut_p$ is locally a smooth
hypersurface, and every point of this regular part is joined to $p$
by exactly two minimizing geodesics, along neither of which the cut point is conjugate to $p$. Near such a point, the function $d_p$ is the minimum of two smooth functions whose gradients are distinct. In particular,
for $\Haus^{n-1}$--almost every $q\in\cut_p$ there are exactly two
minimizing geodesics from $p$ to $q$.
\end{theorem}

The description of the cut locus outside a set of Hausdorff dimension at most $n-2$ can be found in~\cite[Theorem~2.2]{ardgui} and implies the other assertions. The last one, for almost every point of the intersection of the cut locus with a metric sphere (which is what we need in the sequel), already appears in~\cite[Lemma~1.1]{gripansu}; see also~\cite{BMR09,manmasura}.
The bound on the Hausdorff dimension of the set of conjugate cut points is also proved in~\cite[Proposition~B.1]{figrifvil}, for compact manifolds, while related regularity
properties of the cut time and the cut locus are discussed in~\cite{castriff,itohtana}.

Given $v\in\SSS_p^{n-1}$, we choose an orthonormal basis $e_1,\ldots,e_{n-1}$ of $v^\perp$ and we denote by $Y_i$ the Jacobi field along $\gamma_v$ with $Y_i(0)=0$ and $D_tY_i(0)=e_i$, where $D_t$ is the covariant derivative along $\gamma_v$. The radial Jacobian
\begin{equation}\label{eq:jacobian}
\cJ(t,v)=\abs{Y_1(t)\wedge\cdots\wedge Y_{n-1}(t)}
\end{equation}
is positive for $0<t<\rho_p(v)$ and is smooth there; its definition as a norm also makes sense at conjugate times. We have $\cJ(t,v)/t^{n-1}\to1$ as $t\mathrel{\vcenter{\hbox{\scalebox{0.70}{$\searrow$}}}}0$, uniformly in $v$. In the sequel, we will use the identity between the logarithmic derivative of the radial Jacobian and the Laplacian of the distance, and a Lipschitz estimate for the radial Jacobian, which holds also at the conjugate times and gives the semiconcavity of the volume.

\begin{lemma}\label{lem:jacobian}
For every $v\in\SSS_p^{n-1}$ and $0<t<\rho_p(v)$,
\begin{equation}\label{eq:jac-log}
\frac{\partial}{\partial t}\log\cJ(t,v)=\Delta d_p(\gamma_v(t))\,.
\end{equation}
Moreover, for every $L>0$ there exists $C_L>0$ such that
\begin{equation}\label{eq:jac-lipschitz}
\abs{\cJ(t,v)-\cJ(s,v)}\leqslant C_L(t-s)
\qquad(0\leqslant s<t\leqslant L)\,,
\end{equation}
uniformly in $v\in\SSS_p^{n-1}$, even when $s$ or $t$ is a conjugate time.
\end{lemma}
\begin{proof}
Before the cut time, the Jacobi fields $Y_i$ satisfy
$D_tY_i=\nabla_{Y_i}\nabla d_p$. Writing
$G(t)=\bigl(g(Y_i(t),Y_j(t))\bigr)_{i,j}$ and differentiating its
determinant gives
$\partial_t\log\cJ=\frac12\tr(G^{-1}G')=\Delta d_p$,
since $\Hess\,d_p(\nabla d_p,\cdot)=0$.
For the second assertion, we choose an orthonormal frame of $v^\perp$ depending continuously on $v$, locally, and we set
$\xi(t,v)=Y_1(t)\wedge\cdots\wedge Y_{n-1}(t)$.
A change of the orthonormal frame changes $\xi$ only by a sign, so
$\abs{D_t\xi}$ is a continuous, frame--independent function, bounded
on $[0,L]\times\SSS_p^{n-1}$. Comparing the exterior products at
$s$ and $t$ after parallel transport yields
$\abs{\abs{\xi(t,v)}-\abs{\xi(s,v)}}\leqslant
\int_s^t\abs{D_\tau\xi(\tau,v)}\,d\tau$.
This proves the required estimate without dividing by the Jacobian, hence also at the times where the latter vanishes.
\end{proof}

We denote by $n_p(q)$ the number, possibly infinite, of minimizing geodesics connecting $p$ to $q$, and we introduce the weight
\begin{equation}\label{eq:weight}
\wsphere_r(v)=
\begin{cases}
1 & \text{if }\rho_p(v)>r\\
1/n_p(\gamma_v(r)) & \text{if }\rho_p(v)=r\\
0 & \text{if }\rho_p(v)<r\,.
\end{cases}
\end{equation}
When $n_p(q)=+\infty$, the reciprocal is understood to be zero. The differential of the map $v\mapsto\exp_p(rv)$ sends $e_i$ to $Y_i(r)$, hence its Jacobian is $\cJ(r,\cdot)$. By the area formula for this map (see~\cite{fede,simon}), in the integral on $\SSS_p^{n-1}$ of this Jacobian multiplied by the weight $\wsphere_r$, $\Haus^{n-1}$--almost every point of the sphere $\partial B_r(p)$ is counted exactly once, while without the factor $1/n_p$ every point of $F_r$ would be counted as many times as the number of minimizing geodesics connecting it to $p$. This is the source of the distinction between the three notions of area.

\begin{theorem}[Areas at arbitrary radii]\label{thm:structure}
For every $r>0$, the metric sphere $\partial B_r(p)$ is $\Haus^{n-1}$--rectifiable and has finite area. Moreover,
\begin{equation}\label{eq:area-representation}
A_p(r)=\int_{\SSS_p^{n-1}}\wsphere_r(v)\,\cJ(r,v)\,d\mu(v)\,.
\end{equation}
The function $A_p$ has finite one--sided limits at every positive radius, given by
\begin{equation}\label{eq:area-limits}
A_p(r^-)=\int_{\{\rho_p\geqslant r\}}\cJ(r,v)\,d\mu(v)
\qquad\text{and}\qquad
A_p(r^+)=\int_{\{\rho_p>r\}}\cJ(r,v)\,d\mu(v)\,.
\end{equation}
Moreover, for every $r>0$,
\begin{equation}\label{eq:half-jump}
A_p(r^-)-A_p(r)=A_p(r)-A_p(r^+)=\Haus^{n-1}(F_r)\,,
\end{equation}
and therefore $A_p(r)=\bigl(A_p(r^-)+A_p(r^+)\bigr)/2$. The set of jump radii, that is, the radii $r$ such that $\Haus^{n-1}(F_r)>0$, is at most countable, and these are precisely the discontinuity points of $A_p$.

For the volume of the ball one has
\begin{equation}\label{eq:volume-coarea}
V_p(r)=\int_0^r A_p(t)\,dt\qquad\text{for every }r\geqslant0\,.
\end{equation}
The function $V_p$ is locally semiconcave, that is, for every $L>0$ there exists a constant $C>0$ such that the function $r\mapsto V_p(r)-Cr^2$ is concave on $[0,L]$. Its one--sided derivatives exist at every positive radius and satisfy
\begin{equation}\label{eq:derivatives}
(V_p)'_-(r)=A_p(r^-)\qquad\text{and}\qquad (V_p)'_+(r)=A_p(r^+)\,.
\end{equation}
Consequently, $V_p$ is differentiable at $r$ precisely when $\Haus^{n-1}(F_r)=0$, and at such radii $V_p'(r)=A_p(r)$.
\end{theorem}

These identities are known: formula~\eqref{eq:area-representation} is in~\cite[p.~302]{gripansu}, the one--sided limits of the derivative of the volume and the formula for its jumps are in~\cite[Theorem~1]{gripansu} and the fact that the Hausdorff area $A_p(r)$ is the mean of its one--sided limits is explicit, for noncompact manifolds, in~\cite[Section~1.1 and Proposition~1.2]{BMR09}. We recall their proof, since we need the representation formulas in the sequel.
\begin{proof}
The sphere $\partial B_r(p)$ is contained in the image of the compact
unit sphere under the smooth map
$\Phi_r(v)=\exp_p(rv)$, so it is rectifiable and has finite area.
On the set $\{\rho_p>r\}$ this map is an injective immersion onto
$\partial B_r(p)\setminus\cut_p$, and the area formula gives
\begin{equation}\label{eq:regular-area}
\Haus^{n-1}\bigl(\partial B_r(p)\setminus\cut_p\bigr)
=\int_{\{\rho_p>r\}}\cJ(r,v)\,d\mu(v)\,.
\end{equation}
On the level set $E_r=\{v\in\SSS_p^{n-1}\,\,\vert\,\,\rho_p(v)=r\}$,
the same map has image $F_r$ and every point $q\in F_r$ has exactly $n_p(q)$ preimages; hence
\begin{equation}\label{eq:cut-multiplicity}
\int_{E_r}\cJ(r,v)\,d\mu(v)
=\int_{F_r}n_p(q)\,d\Haus^{n-1}(q)\,.
\end{equation}
The left--hand side is finite, so this identity also shows that $n_p(q)$ is finite for $\Haus^{n-1}$--almost every $q\in F_r$. The function $n_p$ is Borel on $F_r$: for every pair of integers $j\geqslant2$ and $m\geqslant1$, the set of $j$--tuples $(v_1,\ldots,v_j)$ of directions in $E_r$ with the same image under $\Phi_r$ and pairwise distances at least $1/m$ is compact, hence the set $\{n_p\geqslant j\}$, which is the union for $m\geqslant1$ of the images of these compact sets under the map $(v_1,\ldots,v_j)\mapsto\Phi_r(v_1)$, is a countable union of compact sets.
Applying the area formula on $E_r$ to the function $1/n_p$, we therefore get
\begin{equation}\label{eq:cut-area}
\int_{E_r}\frac{\cJ(r,v)}{n_p(\gamma_v(r))}\,d\mu(v)
=\Haus^{n-1}(F_r)\,.
\end{equation}
Adding this identity to formula~\eqref{eq:regular-area}, we obtain formula~\eqref{eq:area-representation}.

When $t\uparrow r$, the weights $\wsphere_t(v)$ tend to one on $\{\rho_p\geqslant r\}$ and to zero otherwise, while for $t\mathrel{\vcenter{\hbox{\scalebox{0.70}{$\searrow$}}}} r$ they tend to the indicator of $\{\rho_p>r\}$. The radial Jacobian is bounded on $[0,L]\times\SSS_p^{n-1}$, for every $L>0$. Dominated convergence thus proves formulas~\eqref{eq:area-limits}, and the area formula on the level set $\{\rho_p=r\}$ gives
\begin{equation}\label{eq:jump-detail}
A_p(r^-)-A_p(r)
=\int_{F_r}\bigl(n_p(q)-1\bigr)\,d\Haus^{n-1}(q)\,.
\end{equation}
Since, by Theorem~\ref{thm:cutstructure}, $n_p=2$ at $\Haus^{n-1}$--almost every point of the cut locus, the equality $A_p(r^-)-A_p(r)=\Haus^{n-1}(F_r)$ follows; the remaining equality in formula~\eqref{eq:half-jump}, that is, $A_p(r)-A_p(r^+)=\Haus^{n-1}(F_r)$, follows by formulas~\eqref{eq:area-representation},~\eqref{eq:area-limits} and~\eqref{eq:cut-area}.

Geodesic polar coordinates outside the cut locus give
\begin{equation}\label{eq:polar-volume}
V_p(r)=\int_{\SSS_p^{n-1}}\int_0^{\min\{r,\rho_p(v)\}}\cJ(t,v)\,dt\,d\mu(v)\,.
\end{equation}
Moreover, the coarea formula for the distance function $d_p$, whose gradient has unit norm almost everywhere, yields formula~\eqref{eq:volume-coarea}. In order to show the one--sided differentiability and the semiconcavity of $V_p$, we introduce the function
\begin{equation}\label{eq:fp}
f_p(t)=\int_{\{\rho_p\geqslant t\}}\cJ(t,v)\,d\mu(v)\quad(t>0)
\qquad\text{and}\qquad f_p(0)=0\,.
\end{equation}
The disjoint level sets of $\rho_p$ can have positive $\mu$--measure for at most countably many values of $t$, so formula~\eqref{eq:polar-volume} says that $V_p(r)=\int_0^r f_p(t)\,dt$. The uniform bound in Lemma~\ref{lem:jacobian} applies even at conjugate times. Since $\{\rho_p\geqslant t\}\subseteq\{\rho_p\geqslant s\}$ and the Jacobian is nonnegative, it follows that $f_p(t)-f_p(s)\leqslant C_L\omega_{n-1}(t-s)$, for every $0<s<t\leqslant L$. Thus $f_p(t)-C_L\omega_{n-1}t$ is nonincreasing on $(0,L]$, hence the function $V_p(r)-C_L\omega_{n-1}r^2/2$ is concave on $[0,L]$, that is, $V_p$ is locally semiconcave. Finally, by formulas~\eqref{eq:area-limits}, the left and right limits of $f_p$ are respectively $A_p(r^-)$ and $A_p(r^+)$, which proves formulas~\eqref{eq:derivatives}. The countability and continuity assertions now follow from formula~\eqref{eq:half-jump} and the monotonicity of $f_p(t)-C_L\omega_{n-1}t$ on each bounded interval.
\end{proof}

The perimeter provides a third natural way of measuring a metric sphere. Unlike the Hausdorff area, it is not affected by the intersection $F_r$ of the sphere with the cut locus. The following statement holds for every radius, not only for almost every one. We refer to~\cite[Chapter~3]{ambfupa} for the properties of sets of finite perimeter that we use, which hold also in Riemannian manifolds, being of a local nature.
\begin{proposition}[Perimeter and right limit of the area]\label{prop:perimeter}
For every $r>0$, the open ball $B_r(p)$ has finite perimeter and
\begin{equation}\label{eq:perimeter}
\Per(B_r(p))=A_p(r^+)=\Haus^{n-1}\bigl(\partial B_r(p)\setminus\cut_p\bigr)\,.
\end{equation}
In particular, $A_p(r^-)$, $A_p(r)$ and $\Per(B_r(p))$ agree at all but at most countably many radii, and differ as in formula~\eqref{eq:half-jump} at the remaining ones.
\end{proposition}
\begin{proof}
By the results of Federer~\cite[Theorems~4.5.6 and~4.5.11]{fede}, a set has finite perimeter if its measure--theoretic boundary, that is, the set of points where neither the set nor its complement has density zero, has finite $\Haus^{n-1}$--measure, and in this case its perimeter is equal to such a measure. The measure--theoretic boundary of the ball $B_r(p)$ is contained in the metric sphere $\partial B_r(p)$, which has finite area, hence the ball has finite perimeter, not larger than $A_p(r)$. Outside $\cut_p$, the metric sphere is a smooth hypersurface, whose points belong to the measure--theoretic boundary of the ball, so that
\[
\Per(B_r(p))\geqslant\Haus^{n-1}\bigl(\partial B_r(p)\setminus\cut_p\bigr)=A_p(r^+)\,.
\]
Hence, if $r$ is not a jump radius, we have $A_p(r^+)\leqslant\Per(B_r(p))\leqslant A_p(r)=A_p(r^+)$, that is, $\Per(B_r(p))=A_p(r)$. For the opposite inequality at an arbitrary radius $r$, we choose a decreasing sequence $r_j\mathrel{\vcenter{\hbox{\scalebox{0.70}{$\searrow$}}}} r$ of radii which are not jump radii. Since metric spheres have zero $n$--dimensional volume, the characteristic functions of the balls $B_{r_j}(p)$ converge to that of $B_r(p)$ in $L^1_{\mathrm{loc}}(M)$. The lower semicontinuity of the perimeter with respect to this convergence then gives
\[
\Per(B_r(p))\leqslant\liminf_{j\to\infty}\Per(B_{r_j}(p))
=\lim_{j\to\infty}A_p(r_j)=A_p(r^+)\,,
\]
and the conclusion follows.
\end{proof}

\begin{example}[The round real projective space]\label{ex:projective}
We consider $M=\R\PP^n$ with its canonical metric of sectional curvature one. For every $p\in M$, the cut time is constant, equal to $\pi/2$, and the cut locus is a totally geodesic copy of $\R\PP^{n-1}$, each of whose points is joined to $p$ by exactly two minimizing geodesics. For $r<\pi/2$ the metric spheres have the same area as the ones of the unit round sphere $\SSS^n$, while at $r=\pi/2$ the map $v\mapsto\exp_p(rv)$ identifies the antipodal points of $\SSS_p^{n-1}$, hence the Hausdorff measure of the metric sphere is one half of the corresponding one in $\SSS^n$, and for larger radii the spheres are empty. More precisely,
\begin{equation}\label{eq:rp-example}
A_p(r)=
\begin{cases}
\omega_{n-1}\sin^{n-1}r & 0<r<\pi/2\\
\omega_{n-1}/2 & r=\pi/2\\
0 & r>\pi/2\,.
\end{cases}
\end{equation}
Consequently, at the jump radius one has
\[
A_p\bigl((\pi/2)^-\bigr)=\omega_{n-1}\,,\qquad
A_p(\pi/2)=\frac{\omega_{n-1}}2\,,\qquad
\Per(B_{\pi/2}(p))=A_p\bigl((\pi/2)^+\bigr)=0\,.
\]
The volume $V_p$ is constant for $r\geqslant\pi/2$, equal to half the volume of $\SSS^n$, but is not differentiable at $\pi/2$: its left derivative is $\omega_{n-1}$ and its right derivative is zero. The example shows why a comparison formulated only for almost every radius does not determine the actual area at a jump radius, nor the corresponding equality case. A different example constructed from the real projective plane already appears in~\cite[Example~1.2]{gripansu}, where a conformal change of the metric gives a complete noncompact surface with a jump of the derivative of the volume. Further investigations of the radii at which the function $V_p$ is not smooth and of their relation to topology appear in~\cite{GP97dim2,GP01,pansu97} for surfaces and in~\cite{AGP02} in higher dimension.
\end{example}

The presence of a cut locus does not by itself imply a jump. On a flat
torus, for instance, the cut locus has positive
$\Haus^{n-1}$--measure, but its intersection with any fixed metric
sphere has zero $\Haus^{n-1}$--measure, that is, there are no jump radii. On the other hand, Example~\ref{ex:projective} shows that a discontinuity may occur even for a metric of constant
sectional curvature. Thus it is the geometry of the intersections
$F_r$, rather than the mere nonemptiness of $\cut_p$, that governs the
regularity of $V_p$ and $A_p$.

\begin{remark}\label{rem:loops}
By~\cite[Lemma~1.1]{gripansu}, at $\Haus^{n-1}$--almost every point $q=\exp_p(rv)$ of $F_r$ the two minimizing geodesics from $p$ to $q$ have opposite velocities at $q$, hence $\exp_p(2rv)=p$. Thus, if $r$ is a jump radius, the set of directions $v\in\SSS_p^{n-1}$ such that $\rho_p(v)=r$ and $\gamma_v$ is a geodesic loop at $p$ of length $2r$ has positive measure. This is the case of the projective space, where all the geodesics are closed, with length $\pi$, while in a flat torus the geodesic loops at $p$ of a given length have only finitely many directions.
\end{remark}

\section{Comparison theorems}\label{sec:comparison}
We begin by recalling the standard functions associated with the simply connected space forms. We set
\begin{equation}\label{eq:sn}
\sn_K(t)=
\begin{cases}
\sin(\sqrt{K}t)/\sqrt{K} & K>0\\
t & K=0\\
\sinh(\sqrt{-K}t)/\sqrt{-K} & K<0\,,
\end{cases}
\end{equation}
so that $\sn_K''+K\sn_K=0$ and $\sn_K(0)=0$, $\sn_K'(0)=1$. In the interval where $\sn_K$ is positive, the area of the metric sphere and the volume of the metric ball of radius $r$ in $\MM_K^n$ are
\begin{equation}\label{eq:space-form-area-volume}
A_K(r)=\omega_{n-1}\sn_K^{n-1}(r)\qquad\text{and}\qquad V_K(r)=\int_0^r A_K(t)\,dt\,.
\end{equation}
As usual, we interpret $\pi/\sqrt{K}$ as $+\infty$ for $K\leqslant0$, and the ratios with the functions $A_K$ and $V_K$ are considered only for $0<r<\pi/\sqrt{K}$. The uniform convergence of $\cJ(t,v)/t^{n-1}$ to one, as $t\mathrel{\vcenter{\hbox{\scalebox{0.70}{$\searrow$}}}}0$, implies
\begin{equation}\label{eq:small-radius}
\lim_{r\searrow0}\frac{A_p(r)}{A_K(r)}
=\lim_{r\searrow0}\frac{V_p(r)}{V_K(r)}=1\,.
\end{equation}

We recall the Laplacian and Hessian comparison theorems (see, for instance,~\cite{chavel,petersen3,sakai}), from which the pointwise comparisons of the areas of the spheres will follow, by means of the weight~\eqref{eq:weight}.

\begin{proposition}\label{prop:radial-comparison}
Let $v\in\SSS_p^{n-1}$ and $0<t<\rho_p(v)$. Under the bound
$\Ric\geqslant(n-1)Kg$ one has
\begin{equation}\label{eq:lap-comp}
\Delta d_p(\gamma_v(t))\leqslant(n-1)
\frac{\sn_K'(t)}{\sn_K(t)}
\qquad\text{for }t<\pi/\sqrt{K}\,.
\end{equation}
Under the bound $\Sec\leqslant K$ on the sectional curvature of $(M,g)$, instead, the opposite Hessian comparison is
\begin{equation}\label{eq:hess-comp}
\Hess\,d_p\geqslant\frac{\sn_K'(t)}{\sn_K(t)}g
\quad\text{on }\dot\gamma_v(t)^\perp
\quad\text{for }t<\min\{\rho_p(v),\pi/\sqrt{K}\}\,.
\end{equation}
Consequently, in the same intervals, the ratio $\cJ(t,v)/\sn_K^{n-1}(t)$ is nonincreasing in the first case and nondecreasing in the second.
\end{proposition}

Indeed, along the geodesic $\gamma_v$, before the cut time, the shape operator $B$ of the level sets of $d_p$, that is, the symmetric endomorphism of $\dot\gamma_v^\perp$ associated with $\Hess\,d_p$, satisfies the Riccati equation $B'+B^2+R_{\dot\gamma_v}=0$, where $B'$ is the covariant derivative of $B$ along $\gamma_v$ and $R_{\dot\gamma_v}=R(\,\cdot\,,\dot\gamma_v)\dot\gamma_v$ is the curvature operator in the direction $\dot\gamma_v$, with $R$ the Riemann tensor of $(M,g)$. Moreover, $\tr B=\Delta d_p(\gamma_v)$. Taking the trace and using $\abs{B}^2=\tr(B^2)\geqslant(\tr B)^2/(n-1)$ gives
\begin{equation}\label{eq:riccati-trace}
\frac{d}{dt}\Delta d_p(\gamma_v(t))
\leqslant-\frac{(\Delta d_p(\gamma_v(t)))^2}{n-1}
-\Ric(\dot\gamma_v(t),\dot\gamma_v(t))\,.
\end{equation}
The comparison with the function $(n-1)\sn_K'/\sn_K$, which satisfies the analogous equality with $(n-1)K$ in place of the last term, yields inequality~\eqref{eq:lap-comp}; the analogous comparison for the operator $B$ gives inequality~\eqref{eq:hess-comp}. By Lemma~\ref{lem:jacobian}, these inequalities imply that the ratio $\cJ/\sn_K^{n-1}$ is, respectively, nonincreasing and nondecreasing. Under the bound $\Ric\geqslant(n-1)Kg$, we set, for $0<t<\pi/\sqrt{K}$,
\begin{equation}\label{eq:hdef}
h(t,v)=\frac{\cJ(t,v)}{\sn_K^{n-1}(t)}\,.
\end{equation}
The function $h(\cdot,v)$ is nonincreasing for
$0<t<\rho_p(v)$ and tends to one as $t\mathrel{\vcenter{\hbox{\scalebox{0.70}{$\searrow$}}}}0$.
By continuity, this monotonicity holds up to and including the cut time, when $\rho_p(v)<\pi/\sqrt{K}$.

The relations between the comparisons for the areas and for the volumes are instances of the following elementary fact about the weighted averages of a monotone function, whose equality case will also be used for the rigidity of the volume ratio.

\begin{lemma}\label{lem:weighted-average}
Let $w:(0,b)\to(0,+\infty)$ be continuous and integrable on every
$(0,c)$ with $c<b$, and let $\phi:(0,b)\to\R$ be nonincreasing
and bounded on these intervals. Then
\begin{equation}\label{eq:weighted-average}
\Psi(r)=\frac{\int_0^r\phi(t)w(t)\,dt}
{\int_0^r w(t)\,dt}
\end{equation}
is nonincreasing and $\Psi(r)\geqslant\phi(r)$ for all $0<r<b$.
Equality at $r_0$ holds exactly when $\phi$ is constant on
$(0,r_0]$. Moreover, if $0<r_1<r_2<r_3<b$, then
\begin{equation}\label{eq:weighted-annuli}
\frac{\int_{r_2}^{r_3}\phi(t)w(t)\,dt}
{\int_{r_2}^{r_3}w(t)\,dt}
\leqslant\phi(r_2)\leqslant
\frac{\int_{r_1}^{r_2}\phi(t)w(t)\,dt}
{\int_{r_1}^{r_2}w(t)\,dt}\,.
\end{equation}
If $\phi$ is nondecreasing, all inequalities are reversed.
\end{lemma}
\begin{proof}
Writing $W(r)=\int_0^r w(t)\,dt$, we have
\[
\Psi(r)-\phi(r)=\frac1{W(r)}
\int_0^r\bigl(\phi(t)-\phi(r)\bigr)w(t)\,dt\geqslant0\,.
\]
Because $w$ is positive and $\phi$ is monotone, this integral
vanishes precisely when $\phi$ is constant on $(0,r]$.
The function $\Psi$ is locally absolutely continuous, with
$\Psi'=w(\phi-\Psi)/W\leqslant0$ almost everywhere, and is therefore
nonincreasing. The remaining inequalities follow by comparing
$\phi(t)$ with $\phi(r_2)$ on the two adjacent intervals; changing
$\phi$ to $-\phi$ gives the nondecreasing case.
\end{proof}

\enlargethispage{2\baselineskip}
\begin{theorem}[Bishop--Gromov for balls, spheres and perimeters]\label{thm:bg}
Let $(M,g)$ be complete with $\Ric\geqslant(n-1)Kg$. In the interval $(0,\pi/\sqrt{K})$, the four functions
\begin{equation}\label{eq:four-ratios}
\frac{A_p(r^-)}{A_K(r)}\,,\qquad
\frac{A_p(r)}{A_K(r)}\,,\qquad
\frac{\Per(B_r(p))}{A_K(r)}\,,\qquad
\frac{V_p(r)}{V_K(r)}
\end{equation}
are nonincreasing, have limit one as $r\mathrel{\vcenter{\hbox{\scalebox{0.70}{$\searrow$}}}}0$ and are at most one. Moreover,
\begin{equation}\label{eq:area-volume-bound}
\frac{\Per(B_r(p))}{A_K(r)}\leqslant\frac{A_p(r)}{A_K(r)}
\leqslant\frac{A_p(r^-)}{A_K(r)}\leqslant\frac{V_p(r)}{V_K(r)}\leqslant1\,.
\end{equation}
If $K>0$, then $A_p(\pi/\sqrt{K})=0$ and $\partial B_t(p)=\varempty$ for every $t>\pi/\sqrt{K}$.
\end{theorem}
\begin{proof}
As observed above, the function $t\mapsto h(t,v)$ is nonincreasing before the cut time and tends to one as $t\mathrel{\vcenter{\hbox{\scalebox{0.70}{$\searrow$}}}}0$, hence $0<h(t,v)\leqslant1$ there. Using the representation formula~\eqref{eq:area-representation}, we obtain
\begin{equation}\label{eq:ratio-integral}
\frac{A_p(t)}{A_K(t)}
=\frac1{\omega_{n-1}}\int_{\SSS_p^{n-1}}\wsphere_t(v)h(t,v)\,d\mu(v)\,.
\end{equation}
For every $v\in\SSS_p^{n-1}$, the function $t\mapsto\wsphere_t(v)h(t,v)$ is nonincreasing: before the cut time the weight is one and $h(\cdot,v)$ is nonincreasing, at the cut time the weight is $1/n_p(\gamma_v(t))\leqslant1$ and after the cut time it is zero. Integrating, we obtain the monotonicity of the normalized Hausdorff area at every radius. The two formulas~\eqref{eq:area-limits} prove the same assertion for the left and the right limits; by Proposition~\ref{prop:perimeter} the latter is the perimeter.

Finally, the identity $V_p(r)=\int_0^r A_p(t)\,dt$ shows that the ratio $V_p/V_K$ is the average of the normalized area $A_p/A_K$ with weight $A_K$. Its monotonicity then follows by Lemma~\ref{lem:weighted-average}. By the same lemma, the average over $(0,r)$ is at least the value at $r$ and, by the same argument, it is at least the left limit at $r$, which is the infimum of the normalized area on $(0,r)$: this gives the third inequality in formula~\eqref{eq:area-volume-bound}, while the first two follow by formula~\eqref{eq:half-jump} and Proposition~\ref{prop:perimeter}. The limits at the origin are those of formula~\eqref{eq:small-radius}. If $K>0$, the Bonnet--Myers theorem bounds the cut time by $\pi/\sqrt{K}$, and the radial Jacobian tends to zero, as $t\uparrow\pi/\sqrt{K}$, along any direction whose cut time is $\pi/\sqrt{K}$, which gives the last assertion.
\end{proof}

Grimaldi--Pansu already established the pointwise monotonicity of the normalized Hausdorff area, under a lower bound on the Ricci tensor, in~\cite[Theorem~1(i)]{gripansu}, in comparison with the hyperbolic space, as a consequence of Gromov's improvement~\cite{gromov1} of the comparison theorem of Bishop; their proof uses exactly the weight defined in formula~\eqref{eq:weight}. See also~\cite[Section~2.1]{GP11}. We included the argument in order to collect the corresponding statements for simply connected space forms of arbitrary curvature, including the ones for the left limit of the area and for the perimeter. The monotonicity of the ratio $V_p/V_K$ is the classical Bishop--Gromov theorem.

Under the upper sectional curvature bound $\Sec\leqslant K$, the classical comparison of G\"unther~\cite{gunther} gives the opposite monotonicity below the injectivity radius: the ratio $A_p(t)/A_K(t)$ is nondecreasing for $0<t<\min\{\injrad(p),\pi/\sqrt{K}\}$ and tends to one as $t\mathrel{\vcenter{\hbox{\scalebox{0.70}{$\searrow$}}}}0$. In particular, $A_p(t)\geqslant A_K(t)$ in this interval. Indeed, below the injectivity radius the weight in formula~\eqref{eq:area-representation} is identically one, so the assertion follows by integrating the radial Jacobian comparison of Proposition~\ref{prop:radial-comparison}.

The value of the area at a jump is also relevant for the estimates averaged over the center of the ball, such as the ones in the recent preprint of Kwong~\cite{Kwong26}, where the area identity which is used holds only at almost every radius, whereas some of the resulting upper bounds have continuous right--hand sides.
\begin{remark}\label{rem:average-kwong}
Let $M$ be compact and let
\[
\overline A(r)=\frac1{\vol(M)}\int_M A_p(r)\,d\vol(p)\,.
\]
Here, for every fixed $r>0$, the functions $p\mapsto A_p(r^\pm)$ and $p\mapsto A_p(r)$ are Borel and bounded: by Theorem~\ref{thm:structure}, the first two are the one--sided derivatives at $r$ of the function $t\mapsto\vol(B_t(p))$, which depends continuously on $p$, and the third is their mean, while the boundedness follows by Theorem~\ref{thm:bg}, since by compactness $\Ric\geqslant(n-1)Kg$ for some $K\leqslant0$.
If $G$ is continuous on an open interval $I\subseteq(0,+\infty)$
and $\overline A(t)\leqslant G(t)$ for almost every $t\in I$,
then in fact $\overline A(r)\leqslant G(r)$ for every $r\in I$.
To see this, we choose a sequence $t_j\uparrow r$ in the set of full measure where this inequality holds. For every center $p$,
$A_p(r)\leqslant A_p(r^-)=\lim_j A_p(t_j)$, by
Theorem~\ref{thm:structure}. Fatou's lemma therefore gives
\[
\overline A(r)
\leqslant\frac1{\vol(M)}\int_M A_p(r^-)\,d\vol(p)
\leqslant\liminf_{j\to\infty}\overline A(t_j)
\leqslant G(r)\,.
\]
In particular, the averaged area bounds in~\cite[Theorem~8, formula~(31), and Theorem~9, formulas~(40)--(41)]{Kwong26}
extend to every radius in the ranges of those results, since the right--hand sides are continuous functions of the radius, by dominated convergence. This observation does not extend
the identity in~\cite[Lemma~6, formula~(27)]{Kwong26} to jump
radii: its right--hand side takes into account only the directions whose cut time is larger than the radius, and the actual Hausdorff area can be different. More precisely, by formulas~\eqref{eq:area-limits} and Proposition~\ref{prop:perimeter}, the right--hand side of that identity is, at every radius, the average over $p\in M$ of the perimeters $\Per(B_r(p))=A_p(r^+)$: in the projective space of Example~\ref{ex:projective} it vanishes at $r=\pi/2$, while $\overline A(\pi/2)=\omega_{n-1}/2$.
\end{remark}

The difference between the two classical area comparisons can be seen directly in the radial integral. Under the Ricci lower bound of Bishop--Gromov, the normalized radial Jacobians are nonincreasing, while the set of minimizing directions $\{v\in\SSS_p^{n-1}\,\,\vert\,\,\rho_p(v)\geqslant t\}$ shrinks as $t$ increases: both effects act in the same direction. Under the sectional curvature upper bound of G\"unther, instead, the normalized Jacobians are nondecreasing but the integration domain still shrinks, so the two effects compete and no global lower area comparison follows. At cut radii the reciprocal multiplicities in formula~\eqref{eq:area-representation} must also be taken into account; as Example~\ref{ex:projective} shows, the lower bound may fail already at the injectivity radius.

For $0\leqslant a<b$, let
$\mathcal A_a^b(p)=B_b(p)\setminus B_a(p)$, so that
$\vol(\mathcal A_a^b(p))=V_p(b)-V_p(a)$.
By Lemma~\ref{lem:weighted-average}, the estimates for the areas of the spheres control not only the volume of a ball, but also the volumes of consecutive annuli.

\begin{corollary}\label{cor:annuli}
Under $\Ric\geqslant(n-1)Kg$, for
$0\leqslant r_1<r_2<r_3<\pi/\sqrt{K}$ one has
\begin{equation}\label{eq:annuli}
\frac{\vol(\mathcal A_{r_2}^{r_3}(p))}{V_K(r_3)-V_K(r_2)}
\leqslant\frac{\vol(\mathcal A_{r_1}^{r_2}(p))}{V_K(r_2)-V_K(r_1)}
\leqslant1\,.
\end{equation}
If $\Sec\leqslant K$, both inequalities are reversed, whenever $0\leqslant r_1<r_2<r_3<\min\{\injrad(p),\pi/\sqrt{K}\}$. In the same range the volume ratio $V_p/V_K$ is nondecreasing.
\end{corollary}
\begin{proof}
By formulas~\eqref{eq:volume-coarea} and~\eqref{eq:space-form-area-volume}, every quotient in formula~\eqref{eq:annuli} is the average of $\phi=A_p/A_K$ over the corresponding interval, with the positive weight $A_K$.
Theorem~\ref{thm:bg} and Lemma~\ref{lem:weighted-average} give the inequalities~\eqref{eq:annuli}, the last one because $\phi\leqslant1$.
For the reversed inequalities, we use that, if $\Sec\leqslant K$, the ratio
$A_p/A_K$ is nondecreasing, by the G\"unther comparison recalled above; its weighted averages
over $(0,r)$ are also nondecreasing, giving the volume statement.
The cases with $r_1=0$ follow by the same argument directly.
\end{proof}

\section{Rigidity}\label{sec:rigidity}
In this section we prove Theorem~\ref{thm:rigidity} and we discuss its consequences. The proof requires a standard observation about the equality in the Riccati comparison, whose short proof we include, since the direction in which the equality propagates matters for the argument.
\begin{lemma}\label{lem:propagate}
Let $(M,g)$ satisfy $\Ric\geqslant(n-1)Kg$, let $v\in\SSS_p^{n-1}$ and $0<\overline t<\rho_p(v)$, with $\overline t<\pi/\sqrt{K}$. If
\begin{equation}\label{eq:lap-equality}
\Delta d_p(\gamma_v(\overline t))
=(n-1)\frac{\sn_K'(\overline t)}{\sn_K(\overline t)}\,,
\end{equation}
then along $\gamma_v$ the same equality holds at every $0<t\leqslant\overline t$. Moreover, throughout this interval, the following identities hold:
\begin{equation}\label{eq:hess-equality}
\begin{gathered}
\Hess\,d_p=\frac{\sn_K'(t)}{\sn_K(t)}g
\quad\text{on }\dot\gamma_v(t)^\perp\\[3pt]
\text{and}\\[3pt]
\Ric(\dot\gamma_v(t),\dot\gamma_v(t))=(n-1)K\,.
\end{gathered}
\end{equation}
\end{lemma}
\pagebreak[3]
\begin{proof}
Along $\gamma_v$, the Laplacian comparison gives
$z(t)=(n-1)\sn_K'(t)/\sn_K(t)-\Delta d_p(\gamma_v(t))\geqslant0$. Using the Riccati inequality~\eqref{eq:riccati-trace} and $\sn_K''=-K\sn_K$, we obtain
\[
z'+\biggl(\frac{\sn_K'}{\sn_K}+\frac{\Delta d_p(\gamma_v)}{n-1}\biggr)z\geqslant0\,.
\]
On each interval $[\varepsilon,\overline t]$, with $\varepsilon>0$, the product of $z$ with a positive integrating factor is nondecreasing. Since $z\geqslant0$ and $z(\overline t)=0$, it follows that $z=0$ throughout $(0,\overline t]$. Equality in the traced Riccati inequality now forces both $\Ric(\dot\gamma_v,\dot\gamma_v)=(n-1)K$ and equality in $\abs{B}^2\geqslant(\tr B)^2/(n-1)$, where $B$ is the shape operator of the metric spheres. Hence $B=(\sn_K'/\sn_K)\Id$, proving formula~\eqref{eq:hess-equality}.
\end{proof}

We will also use the following standard characterization of balls in a space form (see, for instance,~\cite[Section~5.5.3]{petersen3}).

\begin{lemma}\label{lem:space-form-metric}
Let $0<r\leqslant\injrad(p)$ with $r<\pi/\sqrt{K}$. If, for every $0<t<r$, there holds
\[
\Hess\,d_p=\frac{\sn_K'(t)}{\sn_K(t)}g
\quad\text{on the tangent spaces of the metric sphere $\partial B_t(p)$}\,,
\]
then, in geodesic polar coordinates, the metric on $B_r(p)\setminus\{p\}$ is given by
\begin{equation}\label{eq:polar-space-form}
g=dt^2+\sn_K^2(t)g_{\SSS_p^{n-1}}\,,
\end{equation}
where $g_{\SSS_p^{n-1}}$ is the standard metric of the unit sphere $\SSS_p^{n-1}$. In particular, $B_r(p)$ is isometric to the open ball of radius $r$ in $\MM_K^n$.
\end{lemma}

We now set $\phi=A_p/A_K$ and $\phi^\pm(t)=A_p(t^\pm)/A_K(t)$, so that $\phi^+(t)=\Per(B_t(p))/A_K(t)$, by Proposition~\ref{prop:perimeter}. Since the function $\phi$ is nonincreasing, by Theorem~\ref{thm:bg}, and $\phi^\pm$ are its one--sided limits, for every $0<s<r<\pi/\sqrt{K}$ we have
\begin{equation}\label{eq:chain}
\phi^+(r)\leqslant\phi(r)\leqslant\phi^-(r)\leqslant\phi^+(s)\leqslant\phi(s)\leqslant\phi^-(s)\,.
\end{equation}
Hence, an equality between any of the three normalized areas at $s$ and any of them at $r$ implies $\phi^-(r)=\phi^+(s)$, which is the equality~\eqref{eq:sharp-hyp} in Theorem~\ref{thm:rigidity}. Moreover, if in such an equality the normalized area at $r$ is $\phi(r)$ or $\phi^+(r)$, then it coincides with $\phi^-(r)$, hence $\Haus^{n-1}(F_r)=0$, by formula~\eqref{eq:half-jump}. More precisely, by formulas~\eqref{eq:area-limits}, for every $0<s<r<\pi/\sqrt{K}$ we have
\begin{equation}\label{eq:defect}
\omega_{n-1}\bigl(\phi^+(s)-\phi^-(r)\bigr)
=\int_{\{\rho_p\geqslant r\}}\bigl(h(s,v)-h(r,v)\bigr)\,d\mu(v)
+\int_{\{s<\rho_p<r\}}h(s,v)\,d\mu(v)\,,
\end{equation}
where both integrals are nonnegative, as the function $h(\cdot,v)$ is positive before the cut time and nonincreasing up to it: the first one is due to the curvature and the second one to the directions whose cut time is between $s$ and $r$.

\begin{proof}[Proof of Theorem~\ref{thm:rigidity}]
The equality~\eqref{eq:sharp-hyp} says that $\phi^+(s)=\phi^-(r)$, so both nonnegative integrals in formula~\eqref{eq:defect} vanish. Since $h(s,v)>0$ on the open set $\{v\in\SSS_p^{n-1}\,\,\vert\,\,s<\rho_p(v)<r\}$, the vanishing of the second integral implies that this set has zero measure and therefore is empty. As $\SSS_p^{n-1}$ is connected, the image of the continuous function $\rho_p$ cannot meet both $(0,s]$ and $[r,+\infty]$. The first alternative would make $\partial B_r(p)$ empty, contrary to the hypothesis, hence
\begin{equation}\label{eq:injectivity-from-equality}
\rho_p(v)\geqslant r\quad\text{for every }v\in\SSS_p^{n-1}\,,\qquad\text{that is,}\qquad r\leqslant\injrad(p)\,.
\end{equation}

The vanishing of the first integral in formula~\eqref{eq:defect} says that the nonnegative continuous function $v\mapsto h(s,v)-h(r,v)$ has zero integral over $\SSS_p^{n-1}$, hence $h(r,v)=h(s,v)$ for every direction $v$. As the function $h(\cdot,v)$ is nonincreasing on $(0,r]$, it is constant on $[s,r]$ and, differentiating its logarithm, by formula~\eqref{eq:jac-log} we obtain
\[
\Delta d_p(\gamma_v(t))
=(n-1)\frac{\sn_K'(t)}{\sn_K(t)}\qquad(s<t<r)\,.
\]
Lemma~\ref{lem:propagate}, applied at an arbitrary time $\overline t\in(s,r)$, propagates this identity backwards to all positive times smaller than $\overline t$. Since $\overline t$ can approach $r$, we conclude that the Hessian identity~\eqref{eq:hess-equality} holds along every geodesic $\gamma_v$, in the whole interval $(0,r)$. Lemma~\ref{lem:space-form-metric} then shows that $B_r(p)$ is isometric to the open ball of radius $r$ in $\MM_K^n$, and in particular $h(t,v)=1$ for every $0<t<r$ and every direction $v$, hence also $h(r,v)=1$, by continuity.

Finally, as all the weights $\wsphere_t$ are identically one for $0<t<r$, formula~\eqref{eq:ratio-integral} gives $A_p(t)=A_K(t)$ for every $0<t<r$, while the first of formulas~\eqref{eq:area-limits} gives $A_p(r^-)=A_K(r)$. Then, formulas~\eqref{eq:outer-values} follow by formula~\eqref{eq:half-jump} and Proposition~\ref{prop:perimeter}.
\end{proof}

\begin{remark}\label{rem:sharp}
The assumptions and the conclusions of Theorem~\ref{thm:rigidity} cannot be improved, in the following sense.
\begin{enumerate}
\item In the projective space of Example~\ref{ex:projective}, with $K=1$ and $r=\pi/2$, the equality~\eqref{eq:sharp-hyp} holds for every $s<\pi/2$ and $B_{\pi/2}(p)$ is isometric to an open hemisphere of $\SSS^n$, but $\Haus^{n-1}(F_{\pi/2})=\omega_{n-1}/2$: the outer radius can be a jump radius and then $A_p(r)<A_K(r)$.
\item In the flat torus $\R^2/\mathbb{Z}^2$, with $K=0$, we have $A_p(t)=2\pi t$ for every $t\leqslant1/2=\injrad(p)$ and $A_p(t)<2\pi t$ for every $t>1/2$: the case $r=\injrad(p)$ occurs also when the outer radius is not a jump radius.
\item At the vertex of a cone with metric $dt^2+a^2t^2g_{\SSS^{n-1}}$, where $g_{\SSS^{n-1}}$ is the standard metric of the unit sphere $\SSS^{n-1}$ and $0<a<1$, which has nonnegative Ricci tensor away from the vertex, the normalized areas of the spheres centered at the vertex are constant, equal to $a^{n-1}<1$: the smoothness of the metric at the center cannot be dropped.
\end{enumerate}
\end{remark}

\begin{remark}[Volume annulus and metric annulus]\label{rem:cc}
The ``volume annulus implies metric annulus'' theorem of Cheeger and Colding~\cite[Section~4]{cheegcold} deals with the distance function from a compact set, in our case the point $p$, and with an annulus $\{s<d_p<r\}$: if in the annulus the Ricci tensor is bounded below by $(n-1)Kg$, the mean curvature of the inner sphere $\partial B_s(p)$ is not larger than $(n-1)\sn_K'(s)/\sn_K(s)$, in the barrier sense, and the ratio between the volume of the annulus and the area of the inner sphere is the same as in $\MM_K^n$, that is,
\begin{equation}\label{eq:cc}
\frac{V_p(r)-V_p(s)}{A_p(s)}=\frac{V_K(r)-V_K(s)}{A_K(s)}\,,
\end{equation}
then the annulus is isometric to a warped product $(s,r)\times_{\sn_K}X$, for some cross section $X$ (their statement actually holds for more general warping functions). In our setting, the bound on the mean curvature follows by the Laplacian comparison and the equality~\eqref{eq:intro-equality} implies the equality~\eqref{eq:cc}, by formula~\eqref{eq:volume-coarea}, as the normalized area is then constant on $[s,r]$. The equality~\eqref{eq:intro-equality} with $K=0$ is the form in which the assumption is stated in~\cite[Section~5]{weisurvey}, where the conclusion is that the metric on the annulus is a cone metric $dt^2+t^2\widetilde{g}$, for some metric $\widetilde{g}$ on the cross section. Theorem~\ref{thm:rigidity} says that, when the center is a point of the manifold and the bound on the Ricci tensor holds in the whole ball, the warped product is an annulus in $\MM_K^n$: the equality propagates back to the center (Lemma~\ref{lem:propagate}) and the cross section is a round sphere, with no assumption on the injectivity radius. The cones in Remark~\ref{rem:sharp} show that this is not the case if the center is a singular point.
\end{remark}

\begin{corollary}\label{cor:strict}
Let $(M,g)$ satisfy $\Ric\geqslant(n-1)Kg$ and let
\begin{equation}\label{eq:Rp}
R_p=\sup\bigl\{t\in(0,\pi/\sqrt{K})\,\,\big\vert\,\,A_p(t)=A_K(t)\bigr\}
\qquad\text{and}\qquad \sup\varempty=0\,.
\end{equation}
Then, the following assertions hold.
\begin{enumerate}
\item If $0<R_p<+\infty$, the open ball $B_{R_p}(p)$ is isometric to the open ball of radius $R_p$ in $\MM_K^n$ and $R_p\leqslant\injrad(p)$. Equality of the areas need not hold at $R_p$.
\item If $R_p=+\infty$, which is possible only when $K\leqslant0$, the whole manifold $(M,g)$ is isometric to $\MM_K^n$.
\item If $K>0$ and $R_p=\pi/\sqrt{K}$, the manifold $(M,g)$ is moreover isometric to the round sphere of curvature $K$.
\end{enumerate}
Let $L_p=\sup\bigl\{d(p,q)\,\,\big\vert\,\,q\in M\bigr\}\in(0,+\infty]$. For every pair of radii $s<r$ in the set $[R_p,L_p]\cap(0,\pi/\sqrt{K})$, there holds
\begin{equation}\label{eq:strict}
\frac{A_p(r^-)}{A_K(r)}<\frac{\Per(B_s(p))}{A_K(s)}\,.
\end{equation}
In particular, the three normalized areas are strictly decreasing on this set. Finally, if $0<r_0<\min\{\injrad(p),\pi/\sqrt{K}\}$ and $(A_p/A_K)'(r_0)=0$, then $B_{r_0}(p)$ is isometric to the open ball of radius $r_0$ in $\MM_K^n$.
\end{corollary}
\begin{proof}
By monotonicity and the limit one at the origin, the equality $A_p(t)=A_K(t)$ at one radius entails equality at every smaller radius. For each $t<R_p$, Theorem~\ref{thm:rigidity} gives $t\leqslant\injrad(p)$ and, by its proof, the Hessian identity~\eqref{eq:hess-equality} along every geodesic $\gamma_v$, in the interval $(0,t)$. Hence, $R_p\leqslant\injrad(p)$. Applying Lemma~\ref{lem:space-form-metric} on every ball $B_t(p)$ with $0<t<R_p$, we obtain formula~\eqref{eq:polar-space-form} throughout $B_{R_p}(p)\setminus\{p\}$, in geodesic polar coordinates. If $0<R_p<+\infty$, this proves the first assertion. If $R_p=+\infty$, it gives $\rho_p(v)=+\infty$ for every $v\in\SSS_p^{n-1}$ and formula~\eqref{eq:polar-space-form} on the whole manifold $M$, proving the second. In the case $K>0$ and $R_p=\pi/\sqrt{K}$, the same argument gives $\injrad(p)\geqslant\pi/\sqrt{K}$, while Bonnet--Myers provides the reverse bound; the maximal--diameter rigidity theorem then yields the round sphere (see~\cite[Theorem~3.1]{cheng}).

Let now $s<r$ be two radii in the set $[R_p,L_p]\cap(0,\pi/\sqrt{K})$. If the inequality~\eqref{eq:strict} were not true, the equality~\eqref{eq:sharp-hyp} would hold, by the inequalities~\eqref{eq:chain}, and Theorem~\ref{thm:rigidity} would imply that $A_p(t)=A_K(t)$ for every $0<t<r$, hence $R_p\geqslant r>s\geqslant R_p$, which is a contradiction. The strict monotonicity of the three normalized areas then follows by the inequalities~\eqref{eq:chain}.

For the radii smaller than the injectivity radius, the normalized area $A_p/A_K$ is smooth and its derivative is the average over $\SSS_p^{n-1}$ of $\partial_t h\leqslant0$. If the derivative vanishes at $r_0$, the continuity in $v$ gives $\partial_t h(r_0,v)=0$ for every direction. This is equality in the Laplacian comparison at $r_0$, so Lemmas~\ref{lem:propagate} and~\ref{lem:space-form-metric} yield the last assertion.
\end{proof}

The equality of the areas at $R_p$ can actually fail: in the projective space of Example~\ref{ex:projective}, with $K=1$, one has $R_p=\injrad(p)=\pi/2$, and the normalized area is one at every smaller radius but only one half at $R_p$.

\begin{remark}\label{rem:one-radius}
If $A_p(r^-)=A_K(r)$, or $A_p(r)=A_K(r)$, or $\Per(B_r(p))=A_K(r)$, for a single radius $0<r<\pi/\sqrt{K}$, then $V_p(r)=V_K(r)$, by the inequalities~\eqref{eq:area-volume-bound}, hence $B_r(p)$ is isometric to the open ball of radius $r$ in $\MM_K^n$, by the classical equality case in Bishop's inequality (see Proposition~\ref{prop:vol-rigidity} below). Conversely, if $B_r(p)$ is isometric to such a ball, with $p$ corresponding to its center, then $A_p(r^-)=A_K(r)$, but the equalities $A_p(r)=A_K(r)$ and $\Per(B_r(p))=A_K(r)$ can fail, as in the projective space of Example~\ref{ex:projective} with $r=\pi/2$. Hence, in the one--radius rigidity statement for the Hausdorff measure of the metric spheres, the converse implication can fail when $r=\injrad(p)$.
\end{remark}

We conclude this discussion with the rigidity for the ratio of the volumes, which is classical (see, for instance,~\cite[Theorem~4.3]{Esch2} for the equality at two radii), stated in terms of the one--sided derivatives, which exist at every radius.
\begin{proposition}\label{prop:vol-rigidity}
Let $(M,g)$ satisfy $\Ric\geqslant(n-1)Kg$. If for some $0<r<\pi/\sqrt{K}$ one has $V_p(r)=V_K(r)$, then $B_r(p)$ is isometric to the open ball of radius $r$ in $\MM_K^n$. The same conclusion holds if $\beta'_-(r)=0$, where $\beta(t)=V_p(t)/V_K(t)$, in particular, if $\beta(s)=\beta(r)$ for some $0<s<r$.
At every $0<r<\pi/\sqrt{K}$, the one--sided derivatives satisfy
\begin{equation}\label{eq:beta-derivatives}
\beta'_{\pm}(r)=\frac{A_K(r)}{V_K(r)}
\biggl(\frac{A_p(r^\pm)}{A_K(r)}-\beta(r)\biggr)\leqslant0\,.
\end{equation}
\end{proposition}
\begin{proof}
The ratio $\beta$ is the average of $\phi=A_p/A_K$ with weight $A_K$. If $\beta(r)=1$, as $\phi\leqslant1$, we have $\phi(t)=1$ for almost every $t\in(0,r)$, hence for every $t\in(0,r)$, by monotonicity. Then, Theorem~\ref{thm:rigidity}, applied to the pairs of radii smaller than $r$, and its proof give $r\leqslant\injrad(p)$ and the Hessian identity~\eqref{eq:hess-equality} along every geodesic $\gamma_v$, in the whole interval $(0,r)$, hence the conclusion follows by Lemma~\ref{lem:space-form-metric}.
The formula for the one--sided derivatives is the quotient rule,
using Theorem~\ref{thm:structure}. If $\beta'_-(r)=0$, that
formula says that the weighted average of $\phi$ is equal to
its left limit at $r$, which is the infimum of $\phi$ on $(0,r)$. Integrating the nonnegative difference $\phi(t)-\phi^-(r)$ against the weight $A_K$, as in the proof of Lemma~\ref{lem:weighted-average}, we see that $\phi$ is constant on $(0,r)$, necessarily equal to one, hence $\beta(r)=1$. This proves the second rigidity assertion. Finally, if $\beta(s)=\beta(r)$ for some $0<s<r$, the nonincreasing function $\beta$ is constant on $[s,r]$, hence $\beta'_-(r)=0$.
\end{proof}

Finally, we consider large radii. By the monotonicity of the three normalized areas at every radius, their limits at infinity exist, with no need to remove the jump radii.

\begin{proposition}\label{prop:asymptotic}
Let $(M,g)$ satisfy $\Ric\geqslant(n-1)Kg$ with $K\leqslant0$. Then, the limits as $r\to+\infty$ of the four functions in formula~\eqref{eq:four-ratios} exist and coincide:
\begin{equation}\label{eq:asymptotic}
\lim_{r\to+\infty}\frac{A_p(r^-)}{A_K(r)}
=\lim_{r\to+\infty}\frac{A_p(r)}{A_K(r)}
=\lim_{r\to+\infty}\frac{\Per(B_r(p))}{A_K(r)}
=\lim_{r\to+\infty}\frac{V_p(r)}{V_K(r)}\,.
\end{equation}
For $K=0$ their common value is the asymptotic volume ratio $\AVR(M,g)=\lim_{r\to+\infty}V_p(r)/V_0(r)$, which is independent of the center $p$.
\end{proposition}
\begin{proof}
The normalized area $\phi=A_p/A_K$ is nonincreasing and takes
values in $[0,1]$, so it has a limit $\alpha$ at infinity.
By formula~\eqref{eq:volume-coarea}, $\beta=V_p/V_K$ is its average with weight $A_K$.
Since $V_K(r)\to+\infty$ when $K\leqslant0$, splitting the
average at a fixed radius $R$ gives
$\lim_{r\to+\infty}\beta(r)=\alpha$.
The functions $\phi^\pm$ have the same limit by monotonicity: for every fixed $s>0$ and every $r>s$ their values at $r$ are bounded above by $\phi(s)$ and below by $\alpha$; letting
first $r$ and then $s$ tend to infinity proves the assertion.
The perimeter identity~\eqref{eq:perimeter} completes the proof of
formula~\eqref{eq:asymptotic}. For $K=0$, independence from the
center follows from the inclusions between balls whose centers
are a fixed distance apart. 
\end{proof}

On a noncompact manifold, Theorem~\ref{thm:rigidity} implies that these limits are never attained, unless the manifold is isometric to the corresponding simply connected space form.

\begin{corollary}[The limits at infinity are not attained]\label{cor:strict-asymptotic}
Let $(M,g)$ be complete and noncompact, with $\Ric\geqslant(n-1)Kg$ for some $K\leqslant0$, and let $\alpha_p$ be the common value of the limits in formula~\eqref{eq:asymptotic}. If $(M,g)$ is not isometric to $\MM_K^n$, then, for every $r>0$, there holds
\begin{equation}\label{eq:strict-asymptotic}
\alpha_p<\frac{\Per(B_r(p))}{A_K(r)}\leqslant\frac{A_p(r)}{A_K(r)}
\leqslant\frac{A_p(r^-)}{A_K(r)}\leqslant\frac{V_p(r)}{V_K(r)}\,.
\end{equation}
In particular, if $\Ric\geqslant0$ and $(M,g)$ is not isometric to $\R^n$, for every $p\in M$ and $r>0$ we have
\[
\Per(B_r(p))>\AVR(M,g)\,\omega_{n-1}r^{n-1}\,.
\]
\end{corollary}
\begin{proof}
By the inequalities~\eqref{eq:area-volume-bound}, we only need to show the first inequality. We suppose, by contradiction, that $\Per(B_s(p))=\alpha_pA_K(s)$, for some $s>0$. As the normalized areas are nonincreasing and converge to $\alpha_p$ at infinity, by the inequalities~\eqref{eq:chain} we have $\alpha_p\leqslant\phi^-(r)\leqslant\phi^+(s)=\alpha_p$, for every $r>s$, that is, the equality~\eqref{eq:sharp-hyp} holds for every $r>s$. Theorem~\ref{thm:rigidity} thus implies that $r\leqslant\injrad(p)$ and that $B_r(p)$ is isometric to the open ball of radius $r$ in $\MM_K^n$, for every $r>s$. It follows that $(M,g)$ is isometric to $\MM_K^n$, as in the proof of Corollary~\ref{cor:strict}, which is a contradiction.
\end{proof}

For the volumes, the strict inequality $\alpha_p<V_p(r)/V_K(r)$ also follows by the classical two--radius rigidity for the volume ratio in Proposition~\ref{prop:vol-rigidity}. For $K=0$ and $\AVR(M,g)>0$, the strict inequality for the perimeters can also be obtained by combining the one for the volumes with the sharp isoperimetric inequality in manifolds with nonnegative Ricci tensor and Euclidean volume growth (see~\cite{APPS24,brendle23}), applied to the balls $B_r(p)$, while for $K<0$ we are not aware of an analogous argument.

\bibliographystyle{amsplain}
\bibliography{biblio}

\end{document}